\documentclass[11pt]{amsart}
\usepackage{amsmath,amssymb}
\usepackage{needspace}
\numberwithin{equation}{section}

\usepackage[pagebackref,colorlinks=true,linkcolor=blue,citecolor=blue]{hyperref}
\hypersetup{urlcolor=black}
\usepackage{tikz}
\usetikzlibrary{arrows.meta}
\definecolor{Kblue}{RGB}{40,84,115}
\definecolor{Krust}{RGB}{151,77,50}
\definecolor{Kgreen}{RGB}{65,105,85}
\newtheorem{theorem}{Theorem}[section]

\newtheorem{corollary}[theorem]{Corollary}

\newtheorem{definition}{Definition}[section]
\theoremstyle{remark}

\newcommand{\R}{\mathbb R}

\newcommand{\dd}{\,d}

\newcommand{\la}{\lambda}

\newcommand{\sa}{\langle}
\newcommand{\da}{\rangle}

\title[]
{Uniqueness of the fundamental solution for quasilinear equations of
\(p\)-Laplacian type on Carnot groups}
\date{}

\makeatletter
\@ifundefined{subjclassname@2020}{%
  \@namedef{subjclassname@2020}{\textup{2020} Mathematics Subject Classification}%
}{}
\makeatother


\author{Nicola Garofalo}

\address{School of Mathematical and Statistical Sciences\\ Arizona State University\\ Tempe, AZ 85287-1804}
\email{Nicola.Garofalo@asu.edu}

\begin{document}

\begin{abstract}
In this paper we settle the question of uniqueness of the positive
fundamental solution, vanishing at infinity, of quasilinear operators
modeled on the horizontal \(p\)-Laplacian in a Carnot group of arbitrary
step and homogeneous dimension \(Q\), when \(1<p<Q\). As a consequence,
when the operator is invariant under the group dilations, we prove that
such fundamental solution is homogeneous of degree \((p-Q)/(p-1)\). This
extends to the nonlinear setting a well-known theorem of Folland for the
linear case \(p=2\), and it answers a question raised in the author's
2014 Paris lectures. We also show that, near a nonremovable isolated
singularity, every solution of the horizontal \(p\)-Laplacian which is
bounded from below differs from a constant multiple of the fundamental
solution by a bounded function.
\end{abstract}

\maketitle

\section{Introduction}

In the paper \cite{CDG96} Capogna, Danielli and the author studied a
general class of quasilinear equations associated with H\"ormander
vector fields, allowing measurable coefficients and lower-order terms. 
The relevant nonlinear partial differential equations play a role in the   works of Kor\'anyi and Reimann \cite{KoR,KoRaim}, Mostow
\cite{Mo}, Margulis and Mostow \cite{MM}, and Heinonen and Holopainen
\cite{HH97}. One of the main results in \cite{CDG96} states that, for $p$ below the local homogeneous dimension, a positive fundamental solution
$\Gamma_p(x,\cdot)$ with pole at $x$ satisfies, for $y$ near $x$,
the two-sided estimate
\begin{equation}\label{nle}
C_1 \left(\frac{d(x,y)^p}{\operatorname{Vol}(B(x,d(x,y)))}\right)^{\frac{1}{p-1}} \le \Gamma_p(x,y)\le C_2 \left(\frac{d(x,y)^p}{\operatorname{Vol}(B(x,d(x,y)))}\right)^{\frac{1}{p-1}},
\end{equation}
where $d(x,y)$ denotes the Carnot--Carath\'eodory distance associated
with the vector fields, and $B(x,s)$ the corresponding metric ball.
For $p=2$, the upper bound has its linear counterpart in the well-known kernel
estimates of Nagel, Stein and Wainger \cite{NSW} for approximate
inverses of H\"ormander sums of squares. The results in \cite{CDG96} extended Serrin's Euclidean theory of isolated singularities of quasilinear equations \cite{Serrin}.

The inspiration for \eqref{nle} came from the discovery in
\cite[Theorem 2.1]{CDG96} that, when $\mathbb G$ is a group of
Heisenberg type, the horizontal $p$-Laplacian admits the explicit
fundamental solution
\begin{equation}\label{plap}
\Gamma_p(x) = \frac{C_p}{N(x)^{\frac{Q-p}{p-1}}},\qquad 1<p<Q,
\end{equation}
where $C_p>0$ depends only on $p$, on the group and on the normalization
of Haar measure. Here, for $x=(z,\sigma)$, the Kor\'anyi--Kaplan gauge
is given by
\[
 N(x)=(|z|^4+16|\sigma|^2)^{1/4}.
\]
For $p=2$, formula \eqref{plap} reduces to Folland's fundamental
solution of the sublaplacian on the Heisenberg group \cite{Fo},
subsequently extended by Kaplan \cite{Ka} to all groups of Heisenberg
type. Since the gauge balls $\{N(x)<s\}$ have Haar volume proportional to
$s^Q$, one can rewrite \eqref{plap} as follows
\[
\Gamma_p(x) = \overline C_p \left(\frac{N(x)^p}{\operatorname{Vol}(B(e,N(x))}\right)^{\frac{1}{p-1}},
\]
and in this form it suggests \eqref{nle}.

Formula \eqref{plap} also lies at the origin of the question studied in
this paper. The intrinsic dilations of a group of Heisenberg type are given
by $\delta_\la(z,\sigma) = (\la z,\la^2 \sigma)$, and one has
\[
 N(\delta_\la x)=\la N(x).
\]
It follows at once that the function in \eqref{plap} is homogeneous of
degree $(p-Q)/(p-1)$ with respect to the dilations.

In a Carnot group of arbitrary step no explicit formula such as
\eqref{plap} is available. Nonetheless, in his seminal paper
\cite[Theorem 2.1]{Folland} Folland constructed a fundamental solution
of any horizontal Laplacian and proved that it is homogeneous of degree $2-Q$.
His proof rests on linearity, and it does not apply to the nonlinear
setting of \cite{CDG96}. On the other hand, the two-sided estimates
\eqref{nle} do not tell whether, as \eqref{plap} would suggest, the
fundamental solution is homogeneous of degree $(p-Q)/(p-1)$. 
This  homogeneity aspect was recorded in \cite{DGP}; see also
\cite[Remark~4.3]{DGM}. The broader question of uniqueness was raised in the
author's lectures \cite[\S 3.5, p.~160]{Paris}.

The purpose of the present paper is to give an affirmative answer to
both questions. To state our main result, for a given Carnot group
$\mathbb G$ we fix an inner product $\langle\cdot,\cdot\rangle$ on the
first layer of its Lie algebra, an orthonormal basis \(X_1,\ldots,X_m\)
of left-invariant horizontal vector fields, and a Haar measure \(dx\);
see \cite{Folland}. We write \(e\) for the identity,
$\{\delta_\la\}_{\la>0}$ for the group anisotropic dilations with homogeneous dimension $Q$, and use the following
notation for the Carnot--Carath\'eodory distance from $e$ and the
corresponding balls
\[
 \rho(x)=d(e,x),\qquad B_s=\{x\in\mathbb G\mid\rho(x)<s\}.
\]
We will routinely identify the horizontal gradient of a function $u$
with the $m$-dimensional vector
\[
 \nabla_{\!H} u=(X_1u,\ldots,X_mu).
\]
Given $1<p<\infty$, the horizontal $p$-Laplacian associated with the
basis $X_1,\ldots,X_m$ is the operator
\[
\Delta_{H,p}u= \operatorname{div}_{\!H}\!\left(|\nabla_{\!H} u|^{p-2}\nabla_{\!H} u\right).
\]
More generally, we consider quasilinear operators of the form
\begin{equation}\label{A}
 \mathcal L_{\mathcal A} u=-\operatorname{div}_{\!H}\mathcal A(x,\nabla_{\!H} u),
\end{equation}
where \(\mathcal A\colon\mathbb G\times\R^m\to\R^m\) is assumed measurable in \(x\) and continuous
in \(\xi\) for almost every \(x\). In the spirit of the nonlinear
potential theory in \cite{HKM}, we suppose that for some
\(0<\alpha\le\beta<\infty\), almost every \(x\) and every
\(\xi\in\R^m\),
\begin{align}
\sa\mathcal A(x,\xi),\xi\da &\ge \alpha |\xi|^p, &
 |\mathcal A(x,\xi)|&\le\beta |\xi|^{p-1}, \label{growthA}\\
 \mathcal A(x,t\xi)&=t^{p-1}\mathcal A(x,\xi) && (t>0). \label{degreeA}
\end{align}
We also assume that $\mathcal A$ is strictly monotone in the gradient,
that is, for almost every $x$ and whenever \(\xi\ne\zeta\),
\begin{equation}\label{mono}
 H_x(\xi,\zeta):=
 \sa\mathcal A(x,\xi)-\mathcal A(x,\zeta),\xi-\zeta\da>0.
\end{equation}
We note explicitly that \eqref{degreeA} and \eqref{mono} imply
\begin{equation}\label{pass}
H_x(t \xi,t \zeta) = t^p H_x(\xi,\zeta).
\end{equation}
We fix the pole at the identity $e$. For a pole elsewhere, left
translation gives an operator of the same class with translated
coefficients.
We say that the
monotonicity is \emph{uniform near $e$} if there exists
$R_0>0$ such that, for every $0<t<1$, there is a constant $c_t>0$ with
\begin{equation}\label{uniformA}
 H_x(\xi,\zeta)\ge c_t\bigl(|\xi|+|\zeta|\bigr)^p\ \ \ \ 
 \text{whenever}\qquad
 |\xi-\zeta|\ge t\bigl(|\xi|+|\zeta|\bigr),
\end{equation}
for almost every $x\in B_{R_0}$. The radius $R_0$ is the same for all
$t$, while $c_t$ may depend on $t$. For example, $\mathcal A(x,\xi) = b(x) |\xi|^{p-2} \xi$, where $0<b_0 \le b(x) \le b_1<\infty$, with $b(x)$ measurable, satisfies \eqref{uniformA}.

\begin{definition}
A \emph{fundamental solution} of $\mathcal L_{\mathcal A}$ with mass
$a>0$ and pole at $e$ is a positive function
$\Gamma_p\in W^{1,p}_{H,\mathrm{loc}}(\mathbb G\setminus\{e\})$ such that
$\mathcal A(x,\nabla_{\!H}\Gamma_p)\in L^1_{\mathrm{loc}}(\mathbb G)$ and
\begin{equation}\label{unit}
 \int_{\mathbb G}\sa\mathcal A(x,\nabla_{\!H}\Gamma_p),\nabla_{\!H}\varphi\da \dd x= a \varphi(e)
 \qquad\forall\varphi\in C_0^\infty(\mathbb G).
\end{equation}
\end{definition}

When $a = 1$ we say that $\Gamma_p$ has unit mass at $e$. Away from the
pole we always use the continuous representative of $\Gamma_p$; see
\cite{CDG93}.

Our main result is the following.
\Needspace{22\baselineskip}
\begin{theorem}[Uniqueness and homogeneity]\label{main}
Let $\mathbb G$ be a Carnot group. Given 
$1<p<Q$, assume that $\mathcal A$ satisfies \eqref{growthA}--\eqref{uniformA}. 
If $u,v$ are fundamental
solutions of $\mathcal L_{\mathcal A}$ with respective masses $a,b>0$
at $e$, both tending to zero at infinity, then
\begin{equation}\label{uv}
 u=\left(\frac ab\right)^{\frac1{p-1}}v
 \qquad\text{on }\mathbb G\setminus\{e\}.
\end{equation}
If moreover, for every $\la>0$, almost every $x\in \mathbb G$ and every
$\xi\in \R^m$,
\begin{equation}\label{dilationA}
 \mathcal A(\delta_\la x,\xi)=\mathcal A(x,\xi),
\end{equation}
then every fundamental solution $\Gamma_p$ with mass $a>0$ at $e$ and
vanishing at infinity satisfies, for every $x\ne e$ and every $\la>0$,
\begin{equation}\label{homogeneous}
 \Gamma_p(\delta_\la x)=\la^{(p-Q)/(p-1)}\Gamma_p(x).
\end{equation}
\end{theorem}
For the horizontal $p$-Laplacian $\Delta_{H,p}$ the coefficient field is
\[
 \mathcal A(\xi)=|\xi|^{p-2}\xi.
\]
Since this field is independent of $x$, Theorem~\ref{main} contains
the following result, which answers the questions in
\cite[\S 3.5, p.~160]{Paris} recalled above.

\begin{corollary}\label{plaplacian}
Let $\mathbb G$ be a Carnot group and let
$1<p<Q$. 
For each $a>0$ there is a unique positive fundamental solution
$\Gamma_p$ of $-\Delta_{H,p}$ with mass $a$ at $e$ and vanishing at
infinity. It satisfies \eqref{homogeneous}.
\end{corollary}

To place Theorem~\ref{main} in context, we recall that, in the
Euclidean space, Kichenassamy and V\'eron proved uniqueness for the singular
Dirichlet problem in bounded domains with regular boundary, see
\cite[\S 2]{KV}. Their result in the whole space states, in particular,
that for \(1<p<n\) a \(p\)-harmonic function in
\(\R^n\setminus\{0\}\) satisfying
\[
 |u(x)|\le C(1+|x|^{\frac{p-n}{p-1}}),
\]
has the form
\[
 u(x)=c_1|x|^{\frac{p-n}{p-1}}+c_2
\]
for some constants $c_1,c_2$. The approach rests in an essential way on
the a priori $C^{1,\alpha}$ estimates for the $p$-Laplacian. For equations such as $\Delta_{H,p} u = 0$, corresponding H\"older estimates of the horizontal gradient are presently known in the Heisenberg group \cite{MZ} and, more
generally, for H\"ormander vector fields of step two \cite{CM}, but in
a Carnot group of arbitrary step no result of this type is presently
available when $p\not=2$. On the other hand, our proof of Theorem \ref{main} does not rest on any higher regularity of the horizontal gradient. The only regularity input is the interior H\"older continuity of
solutions \cite{CDG93}.

The two crucial ingredients of our proof are the estimates near the pole \eqref{nle}, and a comparison of
quotients considered in unpublished notes of Danielli and the author
\cite{DG}, subsequently cited in \cite{DGS,DGP}, and we next briefly sketch  the main steps. 

Let $u$ and $v$ be
two fundamental solutions and set $q=u/v$. By \eqref{nle}, we deduce that $q$ is
bounded above and away from zero near the pole. After a suitable test function choice involving $q$, we 
show that
\[
 \frac{H_x(\nabla_{\!H}u,q\nabla_{\!H}v)}{v}
\]
is nonnegative and integrable away from the pole, see \eqref{finite} below. Such integrability makes the integral on annuli
shrinking to the pole tend to zero. The assumed uniform monotonicity \eqref{uniformA}
and interior H\"older continuity allow us to  show that $q$ approaches a
constant along a sequence of spheres. Comparison on the exterior
annuli, and using the zero limits at infinity, we finally obtain $u=\kappa v$ for a
positive constant $\kappa$. The pole masses satisfy
$a=\kappa^{p-1}b$. This establishes the uniqueness claim in Theorem \ref{main}. Applying such uniqueness to the dilates of a
fundamental solution finally yields the homogeneity \eqref{homogeneous}.
 
The previous uniqueness results in sub-Riemannian settings concern
the critical case $p=Q$. The subcritical range $1<p<Q$ treated
in Theorem~\ref{main} is substantially different.
One essential difference, but not the only one, is the independence from the radius $r$ of the
horizontal $p$-capacity of rings $(\overline B_r,B_{2r})$. One has in fact for any $p>1$ \cite{CDG96}
\[
 \operatorname{cap}_p(\overline B_r,B_{2r})
 =r^{Q-p}\operatorname{cap}_p(\overline B_1,B_2),
\]
which shows the claimed independence on $r$ when $p=Q$.

Concerning the critical case we mention that, outside the Euclidean framework, Holopainen \cite{Hol90}
proved uniqueness of Green functions for the $n$-Laplacian on $n$-dimensional Riemannian
manifolds. In Carnot groups,
global Green functions when $p=Q$ were constructed by Heinonen and Holopainen
\cite{HH97}. Their uniqueness, up to an additive constant, was
subsequently proved by Balogh, Holopainen and Tyson
\cite[Theorems~1.2 and~1.3]{BHT}. Balogh, Manfredi and Tyson \cite{BMT} used the associated
homogeneous norm to obtain the sharp Moser--Trudinger inequality.
Bonk, Capogna and Zhou
\cite[Theorems~1.1(ii) and~1.2]{BCZ} extended the critical uniqueness
theory to the Cheeger $Q$-Laplacian on complete Ahlfors $Q$-regular
metric measure spaces supporting a $Q$-Poincar\'e inequality. They
obtained uniqueness results on relatively compact regular domains and
on the whole space, with an additive normalization in the global case.
Their global proof combines capacitary estimates with Clarkson's
inequalities to control the $Q$-energy of the difference of two Green
functions.  Finally, Bj\"orn, Bj\"orn, Eriksson-Bique and Zhou \cite[Theorem 1.1]{BBEZ}
proved uniqueness of Green functions on metric domains under a condition
on the growth of the measure near the pole. More precisely, in a complete
metric space with a doubling measure \(\mu\) and supporting a \(p\)-Poincar\'e
inequality, their theorem assumes
\[
 \limsup_{r\downarrow0}
 \left(\frac{\mu(B_r)}{r^p}\right)^{1/(p-1)}
 \int_r^1\left(\frac{s^p}{\mu(B_s)}\right)^{1/(p-1)}
 \frac{ds}{s}=+\infty,
\]
where the balls are centered at the pole. 
In a Carnot group this hypothesis covers the case $p=Q$, but it leaves
open the question addressed in Theorem~\ref{main}. Indeed, since
$|B_s|=|B_1|s^Q$, when \(1<p<Q\) the expression in the above upper limit, up to a constant
equals, with $\vartheta=(Q-p)/(p-1)>0$,
\[
 r^{\vartheta}\int_r^1 s^{-\vartheta}\frac{ds}{s}
 =\frac{1-r^{\vartheta}}{\vartheta}\
 \underset{r\to 0^+}{\longrightarrow}\ \frac{p-1}{Q-p}<\infty.
\]
For \(p=Q\) the same expression equals \(\log(1/r)\), which tends to
\(+\infty\), and the criterion applies.

Returning to the subcritical framework of Theorem \ref{main}, we mention that for $1<p<Q$, Green functions in bounded $p$-regular domains of Carnot
groups were constructed by Danielli and the author in the above mentioned unpublished notes
\cite[Theorems~5.22 and~5.25]{DG}. In metric measure spaces, existence
beyond the Ahlfors regular setting was established by the author and
Marola \cite[\S~4]{GM}; see also \cite[Remark~4.2]{DGM}. Danielli, the
author and Marola \cite{DGM} studied the behavior of these functions
near the pole. See also Bj\"orn, Bj\"orn and Lehrb\"ack \cite{BBL}
on bounded domains, and Bj\"orn and Bj\"orn \cite{BB} on global Green functions.

The comparison of quotients also applies near an isolated
singularity giving the following
conclusion.

\begin{theorem}\label{local}
Let \(\mathbb G\) be a Carnot group of homogeneous dimension \(Q\), let
\(1<p<Q\), and let \(\Gamma_p\) be the fundamental solution of mass \(a>0\)
given by Corollary~\ref{plaplacian}. Let \(\Omega\subset\mathbb G\) be an open set containing
\(e\), and let \(u\in W^{1,p}_{H,\mathrm{loc}}(\Omega\setminus\{e\})\) be a weak
solution of \(-\Delta_{H,p}u=0\) in \(\Omega\setminus\{e\}\), bounded from
below in a punctured neighborhood of \(e\). If the singularity of \(u\) at
\(e\) is not removable, then there exists a number \(\gamma>0\) such that
\(u-\gamma\Gamma_p\) is bounded in a punctured neighborhood of \(e\), and
\[
 \int_{\Omega}|\nabla_{\!H} u|^{p-2}\langle\nabla_{\!H} u,\nabla_{\!H}\varphi\rangle\dd x =a\gamma^{p-1}\varphi(e)
 \qquad\forall \varphi\in C_0^\infty(\Omega).
\]
\end{theorem}

The organization of the paper is as follows. In Section \ref{sec:comparison} we prove Theorem \ref{main}, of which Corollary \ref{plaplacian} is a standard consequence. The proof of Theorem \ref{local} is presented in Section~\ref{sec:local}.

\section{Proof of Theorem \ref{main}}\label{sec:comparison}

Throughout this section the assumptions of Theorem~\ref{main} are in
force. For $0<t<1$, set
\begin{equation}\label{modulus}
 m_t(x)=\min\bigl\{H_x(\xi,\zeta)\mid
     |\xi|+|\zeta|=1,\ |\xi-\zeta|\ge t\bigr\},\ \ \ \ 0<t<1.
\end{equation}
The admissible set in \eqref{modulus} decreases as $t$ increases, so
\begin{equation}\label{mon}
0<s<t<1\ \Longrightarrow\ m_s(x) \le m_t(x).
\end{equation}
For each $t\in(0,1)$, the function
\begin{equation}\label{meas}
x\ \longrightarrow\ m_t(x)\ \ \  \text{is measurable}.
\end{equation}
To see this, fix a countable dense set
$\{(\xi_k,\zeta_k)\}_{k\in\mathbb N}$ in the nonempty compact set
\[
K_t = \{(\xi,\zeta)\in \R^{2m}\mid |\xi|+|\zeta|=1,\ |\xi-\zeta|\ge t\}.
\]
For each $k\in\mathbb N$, the function
$x\mapsto H_x(\xi_k,\zeta_k)$ is measurable because
$\mathcal A(\cdot,\xi_k)$ and $\mathcal A(\cdot,\zeta_k)$ are measurable.
Since a countable infimum of measurable functions is measurable, we infer that 
\[
x\ \longrightarrow\ \underset{k\in \mathbb N}{\inf}\ H_x(\xi_k,\zeta_k)
\]
is measurable. To conclude that $x\to m_t(x)$ is measurable, we are left with proving that 
\[
\underset{k\in \mathbb N}{\inf}\ H_x(\xi_k,\zeta_k) = \underset{(\xi,\zeta)\in K_t}{\min}\ H_x(\xi,\zeta) = m_t(x).
\]
Since obviously $\underset{k\in \mathbb N}{\inf}\ H_x(\xi_k,\zeta_k)\ge m_t(x)$, we only need to prove the opposite inequality.  
To see this, fix almost every $x$ for which the function $(\xi,\zeta)\to H_x(\xi,\zeta)$ is continuous. By the compactness of $K_t$ there exists $(\xi^\star,\zeta^\star)\in K_t$ such that
\[
m_t(x) = H_x(\xi^\star,\zeta^\star).
\]
By the continuity of $H_x$ in $(\xi^\star,\zeta^\star)$, for any $\varepsilon>0$  there exists a $\delta = \delta((\xi^\star,\zeta^\star),\varepsilon)>0$ such that 
\[
(\xi,\zeta)\in K_t\ \ \text{and}\ \ |(\xi^\star,\zeta^\star) - (\xi,\zeta)|<\delta\ \Longrightarrow\ |H_x(\xi^\star,\zeta^\star) - H_x(\xi,\zeta)|<\varepsilon.
\]
By density, there exists one $(\xi_j,\zeta_j)$ which is in the $\delta$-neighborhood of $(\xi^\star,\zeta^\star)$. We thus have
\[
\underset{k\in \mathbb N}{\inf}\ H_x(\xi_k,\zeta_k) \le H_x(\xi_j,\zeta_j)< H_x(\xi^\star,\zeta^\star) + \varepsilon = m_t(x) + \varepsilon.
\]
Letting $\varepsilon \to 0^+$ we reach the desired conclusion 
\[
\underset{k\in \mathbb N}{\inf}\ H_x(\xi_k,\zeta_k)\le m_t(x),
\]
thus proving \eqref{meas}.

The compactness argument above also shows that $m_t(x)>0$ for almost every $x$. Indeed, no pair in $K_t$ satisfies $\xi=\zeta$, and \eqref{mono} makes $H_x$ strictly positive on $K_t$. If $\mathcal A$ is independent of $x$, this minimum is a positive constant. 
For measurable coefficients, the pointwise inequality $m_t(x)>0$ almost everywhere does not imply the existence of $R_0>0$ and $c_t>0$ such that $m_t(x)\ge c_t$ for almost every $x\in B_{R_0}$.

In the proof below, $x$ remains in a fixed annulus while the pairing is
evaluated at $\delta_\la x$. To infer from a vanishing integral that its
two gradient arguments approach one another, the lower bound for $m_t$
must hold on all sufficiently small dilates of that annulus. Condition
\eqref{uniformA} provides this bound.
To relate $m_t$ to \eqref{uniformA}, put
\[
s=|\xi|+|\zeta|>0,\qquad
\xi_0=\frac{\xi}{s},\qquad
\zeta_0=\frac{\zeta}{s}.
\]
If $|\xi-\zeta|\ge ts$, then $(\xi_0,\zeta_0)\in K_t$. By \eqref{pass},
\[
H_x(\xi,\zeta)
=s^pH_x(\xi_0,\zeta_0)
\ge s^p m_t(x).
\]
Hence a lower bound $m_t(x)\ge c_t$ on $B_{R_0}$ implies \eqref{uniformA}. Conversely, applying \eqref{uniformA} to the pairs in $K_t$ gives the same lower bound for their minimum. Thus \eqref{uniformA} is equivalent to
\[
m_t(x)\ge c_t
\qquad\text{for almost every }x\in B_{R_0},
\]
for every $0<t<1$, with $R_0$ independent of $t$.
For example, consider
\[
\mathcal A(x,\xi)=b(x)|\xi|^{p-2}\xi,
\qquad 0<b_0\le b(x)\le b_1<\infty,
\]
with $b$ measurable. Here $m_t(x)$ is $b(x)$ times the minimum over
$K_t$ for the field $|\xi|^{p-2}\xi$. That minimum is positive, and
$b(x)\ge b_0$ gives the required lower bound.

\medskip

\begin{proof}[Proof of Theorem~\ref{main}]
Put
\[
 D=\frac{p-Q}{p-1}<0.
\]
Since the distributional mass is nonzero, the singularity is not
removable,
and alternative (ii) in \cite[Theorem 8.2]{CDG96} holds.
The estimate near the pole in \cite[Theorem 7.2]{CDG96} is stated for
general H\"ormander fields under local doubling and Poincar\'e
bounds. On a Carnot group these bounds hold at every scale \cite{Va,Je,HaK}, but the
conclusion near the pole is all we use. Thus there is $R_1>0$ such that,
for $z=u,v$,
\begin{equation}\label{poles}
 c\rho(x)^D\le z(x)\le C\rho(x)^D,\ \ \ \ 0<\rho(x)<R_1.
\end{equation}
In particular, the quotient
\[
 q=\frac{u}{v}
\]
is bounded above and away from zero in $B_{R_1}\setminus\{e\}$.
Let
\[
 S_s=B_{2s}\setminus\overline B_s,\qquad 4s<R_1.
\]
By \eqref{poles}, we have $z(x)\le Cs^D$ on $B_{4s}\setminus B_{s/2}$, since $\rho(x)$ is comparable to $s$ there. This annulus has Haar measure at most $Cs^Q$. The Caccioppoli estimate therefore gives
\[
\int_{S_s}|\nabla_{\!H}z|^p\dd x
\le Cs^{-p}\int_{B_{4s}\setminus B_{s/2}}z^p\dd x
\le Cs^{Q-p+pD}
=Cs^D,
\]
where the last equality follows from $D=(p-Q)/(p-1)$.
Consequently, by \eqref{growthA} and H\"older's inequality,
\begin{equation}\label{annular}
 \int_{S_s}|\mathcal A(x,\nabla_{\!H} z)|\dd x\le C s^{D(p-1)/p+Q/p}=Cs .
\end{equation}

On every compact subset of $\mathbb G\setminus\{e\}$, $u$ and $v$ are
bounded and $v$ has a positive lower bound. We may therefore apply the
horizontal chain rule \cite[Lemma 3.5(I)]{GN96} to a $C^1$ function with
bounded derivative that agrees with $t\mapsto t^{-1}$ on the range of
$v$. The product rule then gives
\[
q=\frac{u}{v}\in W^{1,p}_{H,\mathrm{loc}}(\mathbb G\setminus\{e\}),
\qquad
\nabla_{\!H}q
=\frac{\nabla_{\!H}u-q\nabla_{\!H}v}{v}.
\]

Let $\eta\ge0$ be a smooth cutoff compactly supported in
$B_{R_1}\setminus\{e\}$. Since $q$ is locally bounded there, the
chain rule also gives
\[
\nabla_{\!H}\left(\frac{q^p}{p}\right)
=q^{p-1}\nabla_{\!H}q.
\]
Choose an open set $U$ with
$\operatorname{supp}\eta\Subset U\Subset B_{R_1}\setminus\{e\}$.
The product rule shows that $\eta q$ and $\eta q^p/p$ belong to
$W_H^{1,p}(U)$ and have compact support in $U$. Smooth approximation
\cite[Theorem 1.13]{GN96}, followed by a cutoff equal to one near
their supports, places both functions in $W_{H,0}^{1,p}(U)$.
By \eqref{growthA}, the two fluxes belong to $L^{p/(p-1)}(U)$.
The weak equations, initially stated for smooth compactly supported
tests, therefore extend to these functions by density. Since $e\notin U$,
their right-hand sides vanish.
Subtracting the two weak equations, we obtain
\begin{align*}
& \int \eta\,
\sa\bigl(\mathcal A(x,\nabla_{\!H}u)
      -q^{p-1}\mathcal A(x,\nabla_{\!H}v)\bigr),\nabla_{\!H}q\da\,\dd x
\\
& =
-\int\sa\big(q\mathcal A(x,\nabla_{\!H}u)
          -\frac{q^p}{p}\mathcal A(x,\nabla_{\!H}v)\big),\nabla_{\!H}\eta\da\,\dd x.
\end{align*}
The formula for $\nabla_{\!H}q$ above and \eqref{degreeA} show that
\[
\sa\bigl(\mathcal A(x,\nabla_{\!H}u)
      -q^{p-1}\mathcal A(x,\nabla_{\!H}v)\bigr),\nabla_{\!H}q\da
=
\frac{H_x(\nabla_{\!H}u,q\nabla_{\!H}v)}{v}.
\]
Hence
\begin{align}\label{quotient}
& \int \eta\,\frac{H_x(\nabla_{\!H}u,q\nabla_{\!H}v)}{v}\,\dd x
\\
& =
-\int\sa\big(q\mathcal A(x,\nabla_{\!H}u)
          -\frac{q^p}{p}\mathcal A(x,\nabla_{\!H}v)\big),\nabla_{\!H}\eta\da\dd x.
\notag
\end{align}

Since the integrand on the left of \eqref{quotient} is nonnegative by
\eqref{mono}, we estimate its integral near the pole using cutoffs that
vanish on progressively smaller balls about $e$.

Fix $R<R_1/8$. The cutoff theorem
\cite[Theorem 1.5]{GN98} gives the requisite horizontal gradient bound.
Here we can take the cutoffs smooth: choose $\chi\in C_c^\infty(B_2)$
with $0\le\chi\le1$ and $\chi=1$ on $B_1$, and set
\[
\chi_r=\chi\circ\delta_{1/r},\qquad
\eta_s=\chi_R(1-\chi_s),\qquad 0<s<R/2.
\]
Then $\eta_s=1$ on $B_R\setminus B_{2s}$ and vanishes on $B_s$
and outside $B_{2R}$. Since the horizontal vector fields have degree
one, $|\nabla_{\!H}\chi_r|\le C/r$. The gradient of $\eta_s$ is
supported in the disjoint annuli $S_s$ and $S_R$, where it is bounded
by $C/s$ and $C/R$, respectively. The flux bound
\eqref{annular} cancels the factor $s^{-1}$ in the gradient of the
inner cutoff. Since $q$ is bounded, the inner boundary contribution
to \eqref{quotient} is bounded independently of $s$. The outer
contribution is finite because $S_R$ is fixed. Hence
\[
 \int_{B_R\setminus B_{2s}}
 \frac{H_x(\nabla_{\!H}u,q\nabla_{\!H}v)}{v}\dd x\le C
 \qquad(0<s<R/2).
\]
By \eqref{mono} and the fact that $v>0$, the integrand is nonnegative, so by monotone convergence letting $s\downarrow0$ gives
\begin{equation}\label{finite}
 \int_{B_R\setminus\{e\}}\frac{H_x(\nabla_{\!H} u,q\nabla_{\!H} v)}{v}\dd x<\infty .
\end{equation}
We next use \eqref{finite} to study $q=u/v$ near $e$. For
$0<\la<R/2$, the dilation $\delta_{1/\la}$ maps
$B_{2\la}\setminus\overline B_{\la/2}$ onto the fixed annulus
\[
 K=B_2\setminus\overline B_{1/2}.
\]
We divide $u\circ\delta_\la$ and $v\circ\delta_\la$ by their common
scale $\la^D$. By \eqref{poles}, the resulting functions are bounded
on a fixed neighborhood of $\overline K$, where the interior estimates
have constants independent of $\la$. Set
\[
 u_\la(x)=\la^{-D}u(\delta_\la x),\qquad
 v_\la(x)=\la^{-D}v(\delta_\la x).
\]
The common factor cancels in their quotient:
\[
 q_\la(x):=\frac{u_\la(x)}{v_\la(x)}
 =\frac{\la^{-D}u(\delta_\la x)}
        {\la^{-D}v(\delta_\la x)}
 =q(\delta_\la x).
\]
In the following calculation, $z$ denotes $u$ or $v$, and $z_\la$
denotes the corresponding rescaled function. Since the horizontal
vector fields have degree one with respect to the dilations,
\[
 \nabla_{\!H} z_\la(x)
 =\la^{1-D}\nabla_{\!H} z(\delta_\la x).
\]
By \eqref{degreeA} and $(1-D)(p-1)=Q-1$, we obtain
\[
 \mathcal A(\delta_\la x,\nabla_{\!H}z_\la(x))
 =\la^{Q-1}\mathcal A(\delta_\la x,
                       \nabla_{\!H}z(\delta_\la x)).
\]
Changing variables in the weak equation for $z$ shows that
\[
 \operatorname{div}_H
 \bigl(\mathcal A(\delta_\la x,\nabla_{\!H}z_\la(x))\bigr)=0
 \qquad\text{in }\mathbb G\setminus\{e\}.
\]
The coefficient field in this equation satisfies \eqref{growthA}
with the same constants $\alpha$ and $\beta$. For $0<\la<R_1/4$, \eqref{poles} and
$\rho(\delta_\la x)=\la\rho(x)$ give, for $z=u,v$,
\begin{equation}\label{rescaledpoles}
 c\rho(x)^D\le z_\la(x)\le C\rho(x)^D
 \qquad(x\in B_4\setminus\overline B_{1/4}).
\end{equation}
In particular, this gives for $x\in B_4\setminus\overline B_{1/4}$, and $0<\la<R_1/4$
\begin{equation}\label{qbound}
 \frac{c}{C}\le q_\la(x)\le\frac{C}{c}.
\end{equation}
The interior H\"older estimate in \cite{CDG93}, applied on the
larger annulus, gives a common modulus of continuity for $u_\la$
and $v_\la$ on $\overline K$. The upper bound for $u_\la$ and
the lower bound for $v_\la$ in \eqref{rescaledpoles} then give
equicontinuity of $q_\la=u_\la/v_\la$ there.
Set
\[
 P_\la=\nabla_{\!H} u_\la,\qquad
 T_\la=q_\la\nabla_{\!H} v_\la.
\]
Caccioppoli's inequality, applied to $u_\la$ and $v_\la$ with a
cutoff equal to one on $K$ and supported in
$B_4\setminus\overline B_{1/4}$, together with
\eqref{rescaledpoles} and \eqref{qbound}, yields for $0<\la<R_1/4$
\begin{equation}\label{PTbound}
 \int_K\bigl(|P_\la|^p+|T_\la|^p\bigr)\dd x\le C.
\end{equation}
The definitions of $P_\la$, $T_\la$, and $v_\la$, together with the
homogeneity of $H_x$ in \eqref{pass}, give
\[
 \frac{H_{\delta_\la x}(P_\la(x),T_\la(x))}{v_\la(x)}
 =\la^{p(1-D)+D}
 \frac{H_{\delta_\la x}\bigl(\nabla_{\!H}u(\delta_\la x),
       q(\delta_\la x)\nabla_{\!H}v(\delta_\la x)\bigr)}
      {v(\delta_\la x)}.
\]
Since $D=(p-Q)/(p-1)$, and Haar measure has degree $Q$, then for $y=\delta_\la x$
\[
 p(1-D)+D=Q,\qquad \dd y=\la^Q\dd x.
\]
Thus
\begin{equation}\label{vanish}
 \int_K \frac{H_{\delta_\la x}(P_\la,T_\la)}{v_\la}\dd x
 =\int_{\delta_\la K}\frac{H_y(\nabla_{\!H} u(y),q(y)\nabla_{\!H} v(y))}{v(y)}\dd y\ 
 \underset{\la\downarrow0}{\longrightarrow}\ 0.
\end{equation}
The limit follows from \eqref{finite}. Indeed, for
$0<\la<R/2$,
\[
\delta_\la K
=B_{2\la}\setminus\overline B_{\la/2}
\subset B_{2\la}\subset B_R.
\]
Since $|B_{2\la}|=(2\la)^Q|B_1|\to0$, the integral over
$B_{2\la}$ tends to zero by the absolute continuity of the
integral in \eqref{finite}.
We next claim that
\begin{equation}\label{convme}
P_\la-T_\la\to0\ \ \ \text{in measure on}\ \ \ \  K. 
\end{equation}
Fix
\(\varepsilon>0\) and choose \(M>\varepsilon\). By
\eqref{PTbound} and Chebyshev's inequality, the set where
\(|P_\la|+|T_\la|>M\) has measure at most \(CM^{-p}\). On the remaining
set, wherever \(|P_\la-T_\la|\ge\varepsilon\) we have
\(|P_\la-T_\la|\ge(\varepsilon/M)(|P_\la|+|T_\la|)\), and the
homogeneity of $H_x$ together with \eqref{modulus} gives
\[
 H_{\delta_\la x}(P_\la,T_\la)
 \ge (|P_\la|+|T_\la|)^p\, m_{\varepsilon/M}(\delta_\la x)
 \ge \varepsilon^p\, m_{\varepsilon/M}(\delta_\la x).
\]
Since $\delta_\la K\subset B_{R_0}$ for small $\la$, the uniform
monotonicity near $e$ gives
\[
 m_{\varepsilon/M}(\delta_\la x)\ge c_{\varepsilon/M}>0
 \qquad\text{for almost every }x\in K.
\]
For the set
\[
 E_\la=
 \{x\in K:|P_\la-T_\la|\ge\varepsilon,\
                |P_\la|+|T_\la|\le M\},
\]
the upper bound for $v_\la$ on $K$ from \eqref{rescaledpoles},
together with \eqref{vanish}, gives
\[
 |E_\la|
 \le \frac{C}{\varepsilon^p c_{\varepsilon/M}}
 \int_K \frac{H_{\delta_\la x}(P_\la,T_\la)}{v_\la}\dd x
 \longrightarrow0.
\]
By \eqref{PTbound}, the measure of the excluded set is at most
$CM^{-p}$, uniformly in $\la$. Letting first $\la\downarrow0$
and then $M\to\infty$ proves
the claim \eqref{convme}. 

Next we prove that
\begin{equation}\label{L1}
 P_\la-T_\la\longrightarrow0\qquad\text{in }L^1(K).
\end{equation}
By \eqref{PTbound} and the triangle inequality,
\[
\|P_\la-T_\la\|_{L^p(K)}\le C,
\]
independently of $\la$. We split $K$ into the set where
$|P_\la-T_\la|\le\varepsilon$ and its complement. On the latter,
H\"older's inequality gives
\[
 \int_K|P_\la-T_\la|\dd x
 \le \varepsilon|K|
 +C\bigl|\{x\in K:|P_\la-T_\la|>\varepsilon\}\bigr|^{1-1/p}.
\]
Letting $\la\downarrow0$ and then $\varepsilon\downarrow0$ proves
\eqref{L1}. 
Since $D<0$ and $\rho(x)<2$ on $K$, \eqref{rescaledpoles}
gives $v_\la(x)\ge c\,2^D>0$ there. The horizontal quotient
rule and the definitions of $P_\la,T_\la$ yield
\[
\nabla_{\!H}q_\la=\frac{P_\la-T_\la}{v_\la}.
\]
Consequently, by \eqref{L1},
\begin{equation}\label{nhqla}
\|\nabla_{\!H}q_\la\|_{L^1(K)}
\le \frac{1}{c\,2^D}\|P_\la-T_\la\|_{L^1(K)}
\longrightarrow0.
\end{equation}
The interior H\"older estimate in \cite{CDG93} gives a common
H\"older bound for $u_\la$ and $v_\la$ on $\overline K$.
The upper bound for $u_\la$ and the lower bound for $v_\la$
in \eqref{rescaledpoles} therefore give constants
$C_*>0$ and $\alpha>0$, independent of $\la$, such that for $x,y\in\overline K,\ 0<\la<R_1/4$
\begin{equation}\label{qholder}
 |q_\la(x)-q_\la(y)|
 \le C_*d(x,y)^\alpha.
\end{equation}
By \eqref{qbound}, \eqref{qholder}, and the
Arzel\`a--Ascoli theorem, there is a sequence \(\la_j\downarrow0\)
along which \(q_{\la_j}\) converges uniformly on \(\overline K\). 
Let $q_0$ be this uniform limit. For each horizontal vector
field $X_i$ and every $\varphi\in C_0^\infty(K)$, integration
by parts with respect to Haar measure gives
\[
\int_K q_0 X_i\varphi\,\dd x
=\lim_{j\to\infty}\int_K q_{\la_j}X_i\varphi\,\dd x
=-\lim_{j\to\infty}\int_K (X_iq_{\la_j})\varphi\,\dd x
=0.
\]
The last equality follows from \eqref{nhqla}.

Thus $\nabla_{\!H}q_0=0$ in the distributional sense on $K$.
The set $K$ is connected. Indeed, $Q>p>1$ implies that the
topological dimension of $\mathbb G$ is at least two, so in
exponential coordinates $\mathbb G\setminus\{e\}$ is connected.
The continuous map
\[
x\longmapsto\delta_{1/\rho(x)}x
\]
sends $\mathbb G\setminus\{e\}$ onto $\{\rho=1\}$. Dilating this
sphere by all factors in $(1/2,2)$ gives $K$, which is therefore
connected. The horizontal Poincar\'e inequality on balls
compactly contained in $K$ shows that $q_0$ is locally constant.
Since $q_0$ is continuous, it has the same value throughout $K$;
denote it by $\kappa$. Passing to the limit in \eqref{qbound}
gives $\kappa\ge c/C>0$.

For each $j\in\mathbb N$, the dilation $\delta_{\la_j}$ maps
$\{\rho=1\}$ onto $\{\rho=\la_j\}$. Since
$q_{\la_j}=q\circ\delta_{\la_j}$, uniform convergence on
$\overline K$ gives
\begin{equation}\label{spheres}
 \sup_{\rho=\la_j}\left|\frac uv-\kappa\right|
 =\sup_{\rho=1}|q_{\la_j}-\kappa|
 \longrightarrow0\qquad(j\to\infty).
\end{equation}

We compare $u$ and $v$ on annuli whose inner radii are the
$\la_j$. Fix $0<\varepsilon<\kappa$ and $\tau>0$, and put
\[
w_-=(\kappa-\varepsilon)v-\tau,\qquad
w_+=(\kappa+\varepsilon)v+\tau.
\]
By \eqref{spheres}, there is $j_0$ such that
\[
w_-<u<w_+\qquad\text{on }\{\rho=\la_j\},\quad j\ge j_0.
\]
Since $u$ and $v$ tend to zero at infinity, for all sufficiently
large $R'$ we have $u<\tau$ and
$(\kappa-\varepsilon)v<\tau$ on $\{\rho=R'\}$. As $u,v>0$,
these inequalities give $w_-<u<w_+$ on the outer sphere as well.

Both $w_-$ and $w_+$ solve $\mathcal L_{\mathcal A}w=0$ away
from $e$. Indeed, the constants $\pm\tau$ disappear upon taking
horizontal gradients, and \eqref{degreeA} gives
\[
\mathcal A(x,\nabla_{\!H}w_\pm)
 =(\kappa\pm\varepsilon)^{p-1}
  \mathcal A(x,\nabla_{\!H}v).
\]
Fix $j\ge j_0$ and such an $R'>\la_j$. The strict inequalities
on the two boundary spheres and the continuity of the functions
show that $(u-w_+)_+$ has compact support in
$B_{R'}\setminus\overline B_{\la_j}$. By the horizontal
truncation rule and smooth approximation
\cite[Theorem 1.13]{GN96}, it belongs to
$W^{1,p}_{H,0}(B_{R'}\setminus\overline B_{\la_j})$ and is an
admissible test function there. The fluxes belong to
$L^{p/(p-1)}$ on this annulus by \eqref{growthA}, so the weak
equations extend to this test by density. Subtracting those
equations for $u$ and $w_+$ gives
\[
0=\int_{\{u>w_+\}\cap(B_{R'}\setminus\overline B_{\la_j})}
  H_x(\nabla_{\!H}u,\nabla_{\!H}w_+)\,\dd x.
\]
The integrand is nonnegative by \eqref{mono}; its vanishing
integral gives $\nabla_{\!H}(u-w_+)_+=0$ almost everywhere.
Extend $(u-w_+)_+$ by zero to $B_{2R'}$. It vanishes on
$B_{2R'}\setminus B_{R'}$, so the horizontal Poincar\'e
inequality on $B_{2R'}$ gives $(u-w_+)_+=0$.
Testing in the same way with
$(w_--u)_+$ gives
\[
w_-\le u\le w_+
\qquad\text{in }B_{R'}\setminus\overline B_{\la_j}.
\]
Given $x\ne e$, choose $j\ge j_0$ with $\la_j<\rho(x)$ and
then choose $R'>\rho(x)$ large enough for the outer boundary
inequalities. Thus, at every $x\ne e$,
\[
(\kappa-\varepsilon)v(x)-\tau
\le u(x)\le
(\kappa+\varepsilon)v(x)+\tau.
\]
Letting $\tau\downarrow0$ and then $\varepsilon\downarrow0$ gives
\[
u=\kappa v\qquad\text{on }\mathbb G\setminus\{e\}.
\]
For $\varphi\in C_0^\infty(\mathbb G)$ with $\varphi(e)=1$,
\eqref{unit} and \eqref{degreeA} now give
\[
a
=\int_{\mathbb G}\mathcal A(x,\nabla_{\!H}u)
       \cdot\nabla_{\!H}\varphi\,\dd x
=\kappa^{p-1}
 \int_{\mathbb G}\mathcal A(x,\nabla_{\!H}v)
       \cdot\nabla_{\!H}\varphi\,\dd x
=\kappa^{p-1}b.
\]
Hence $\kappa=(a/b)^{1/(p-1)}$, as asserted.

This proves \eqref{uv}. Assume now \eqref{dilationA}, and let
$\Gamma_p$ be a fundamental solution with mass $a>0$ at $e$
and zero limit at infinity. Fix $\la>0$ and set
\[
 w(x)=\la^{-D}\Gamma_p(\delta_\la x).
\]
The homogeneity of the horizontal vector fields gives
\[
 \nabla_{\!H}w(x)=\la^{1-D}
                  (\nabla_{\!H}\Gamma_p)(\delta_\la x),
\]
while \eqref{degreeA}, \eqref{dilationA}, and
$(1-D)(p-1)=Q-1$ give
\[
 \mathcal A(x,\nabla_{\!H}w(x))
 =\la^{Q-1}
   \mathcal A\bigl(\delta_\la x,\nabla_{\!H}\Gamma_p(\delta_\la x)\bigr).
\]
These identities give
$w\in W^{1,p}_{H,\mathrm{loc}}(\mathbb G\setminus\{e\})$
and $\mathcal A(x,\nabla_{\!H}w)\in L^1_{\mathrm{loc}}(\mathbb G)$,
using the corresponding properties of $\Gamma_p$. For
$\varphi\in C_0^\infty(\mathbb G)$, put
\[
 \psi(y)=\varphi(\delta_{1/\la}y).
\]
Under the substitution $y=\delta_\la x$,
\[
 \dd x=\la^{-Q}\dd y,\qquad
 (\nabla_{\!H}\varphi)(\delta_{1/\la}y)
   =\la\nabla_{\!H}\psi(y).
\]
The weak equation for $\Gamma_p$ therefore gives
\[
 \begin{aligned}
 &\int_{\mathbb G}\mathcal A(x,\nabla_{\!H}w)
                    \cdot\nabla_{\!H}\varphi\dd x\\
 &\qquad=\la^{Q-1}\la^{-Q}\la
          \int_{\mathbb G}\mathcal A(y,\nabla_{\!H}\Gamma_p)
                    \cdot\nabla_{\!H}\psi\dd y
 =a\psi(e)=a\varphi(e).
 \end{aligned}
\]
Since $\la^{-D}>0$ and $\Gamma_p>0$, we have $w>0$.
Also $\rho(\delta_\la x)=\la\rho(x)$, so $w(x)\to0$ as
$\rho(x)\to\infty$. Thus $w$ is a fundamental solution with
mass $a$ and zero limit at infinity. The uniqueness just proved,
applied to $w$ and $\Gamma_p$, gives $w=\Gamma_p$.
Since $\la>0$ was arbitrary, this is \eqref{homogeneous}.
\end{proof}

\section{Isolated singularities}\label{sec:local}

\begin{proof}[Proof of Theorem~\ref{local}]
In this proof
\[
 \mathcal A(\xi)=|\xi|^{p-2}\xi,\qquad
 H(\xi,\zeta)=\bigl(\mathcal A(\xi)-\mathcal A(\zeta)\bigr)
                  \cdot(\xi-\zeta).
\]
Put
\[
 v=\Gamma_p,\qquad D=\frac{p-Q}{p-1}<0.
\]
After adding a constant, we may suppose that $u>0$ in a punctured
ball about $e$. This changes neither the equation nor the conclusion
of the theorem. Since the singularity is not removable, the
alternative in \cite[Theorem 8.2]{CDG96} and the estimate
\cite[Theorem 7.2]{CDG96} used in the preceding proof give
\[
 c\rho(x)^D\le u(x)\le C\rho(x)^D
 \qquad(0<\rho(x)<R_1)
\]
for some $R_1>0$ with $\overline B_{R_1}\subset\Omega$.
For $v$ these inequalities follow from \eqref{homogeneous}. Indeed,
\[
 v(x)=\rho(x)^D
       v\bigl(\delta_{1/\rho(x)}x\bigr),
\]
and the point $\delta_{1/\rho(x)}x$ lies on the compact sphere
$\{\rho=1\}$, where $v$ is continuous and positive. Upon adjusting
$c$ and $C$, we have \eqref{poles} for both $u$ and $v$. In
particular, $q=u/v$ is bounded above and away from zero near $e$.

We can now repeat the part of the proof of Theorem~\ref{main}
preceding the comparison on exterior annuli. The estimates
\eqref{annular} and \eqref{quotient} use the equations only away
from $e$; they give the finite monotonicity integral \eqref{finite}.
After rescaling, \eqref{vanish} makes this integral tend to zero on
$K=B_2\setminus\overline B_{1/2}$. The uniform monotonicity of
$|\xi|^{p-2}\xi$ and the interior H\"older estimate then give
\eqref{nhqla} and the uniform convergence of a subsequence of
$q_\la$ to a positive constant. Thus there are
$\la_j\downarrow0$ and $\gamma>0$ such that
\begin{equation}\label{spheresloc}
 \sup_{\rho=\la_j}|u/v-\gamma|\longrightarrow0
 \qquad(j\to\infty).
\end{equation}

Fix $0<R<R_1/8$ and set
\[
 M=\max_{\rho=R}|u-\gamma v| .
\]
For $0<\varepsilon<\gamma$ and $\tau>0$, put
\[
 w_-=(\gamma-\varepsilon)v-M-\tau,\qquad
 w_+=(\gamma+\varepsilon)v+M+\tau.
\]
The homogeneity of the horizontal $p$-Laplacian shows that $w_-$
and $w_+$ are $p$-harmonic away from $e$. On the outer sphere,
the definition of $M$, the positivity of $v$, and $\tau>0$ give
\[
 w_-<u<w_+\qquad\text{on }\{\rho=R\}.
\]
By \eqref{spheresloc}, these inequalities hold on
$\{\rho=\la_j\}$ for all sufficiently large $j$. For such $j$,
both $(u-w_+)_+$ and $(w_--u)_+$ have compact support in
$B_R\setminus\overline B_{\la_j}$. They belong to
$W^{1,p}_{H,0}$ of this annulus and are admissible in the weak
equations, exactly as in the comparison step of
Theorem~\ref{main}. Testing with $(u-w_+)_+$ gives
\[
 \int_{\{u>w_+\}\cap(B_R\setminus\overline B_{\la_j})}
 H(\nabla_{\!H}u,\nabla_{\!H}w_+)\dd x=0.
\]
Strict monotonicity and the Poincar\'e inequality give
$(u-w_+)_+=0$. The test $(w_--u)_+$ gives the other inequality.
Consequently,
\[
 |u-\gamma v|\le\varepsilon v+M+\tau
 \qquad\text{in }B_R\setminus\overline B_{\la_j}.
\]
Every $x\in B_R\setminus\{e\}$ belongs to one of these annuli.
Letting $\tau\downarrow0$ and then $\varepsilon\downarrow0$
therefore yields
\begin{equation}\label{localbound}
 |u-\gamma\Gamma_p|\le M
 \qquad\text{in }B_R\setminus\{e\}.
\end{equation}

We next show that the flux of $u$ has a point mass at $e$.
The estimate \eqref{annular}, applied to $u$ with the present field,
gives
\[
 \int_{B_{2r}\setminus\overline B_r}
       |\mathcal A(\nabla_{\!H}u)|\dd x\le Cr
 \qquad(0<4r<R_1).
\]
The sum of these bounds over dyadic annuli is finite. Hence
$\mathcal A(\nabla_{\!H}u)\in L^1_{\mathrm{loc}}(\Omega)$, and
its distributional divergence is supported at $e$.

To see that this distribution is a multiple of the Dirac mass,
take $\varphi\in C_0^\infty(\Omega)$ with $\varphi(e)=0$ and use
the cutoff $\chi_r$ from the preceding proof. Since
$(1-\chi_r)\varphi$ is supported away from $e$, its weak equation
vanishes. Thus
\[
 \int_\Omega\sa\mathcal A(\nabla_{\!H}u),
                    \nabla_{\!H}\varphi\da\dd x
 =
 \int_\Omega\sa\mathcal A(\nabla_{\!H}u),
                    \nabla_{\!H}(\chi_r\varphi)\da\dd x .
\]
Since $\varphi(e)=0$ and $\nabla_{\!H}\varphi$ is bounded near
$e$, integration along horizontal curves gives
$|\varphi(x)|\le C_\varphi\rho(x)$.
Together with $|\nabla_{\!H}\chi_r|\le C/r$, this yields
\begin{align*}
 &\left|\int_\Omega\sa\mathcal A(\nabla_{\!H}u),
                    \nabla_{\!H}(\chi_r\varphi)\da\dd x\right| \le
 C_\varphi\int_{B_{2r}}|\mathcal A(\nabla_{\!H}u)|\dd x
 \\
 & +
 C_\varphi\int_{B_{2r}\setminus\overline B_r}
                     |\mathcal A(\nabla_{\!H}u)|\dd x
 \underset{r\to 0^+}{\longrightarrow}\ 0.
 \end{align*}
The first integral tends to zero by local integrability, and the
second is at most $Cr$. The weak functional therefore vanishes
whenever $\varphi(e)=0$. There is a number $\kappa$ such that
\begin{equation}\label{massloc}
 \int_{\Omega}\sa\mathcal A(\nabla_{\!H}u),
                    \nabla_{\!H}\varphi\da\dd x
 =\kappa\varphi(e)
 \qquad\bigl(\varphi\in C_0^\infty(\Omega)\bigr).
\end{equation}
We determine $\kappa$ by rescaling. Recall
\[
 u_\la(x)=\la^{-D}u(\delta_\la x),
 \qquad K=B_2\setminus\overline B_{1/2}.
\]
Choose $\psi\in C_0^\infty(B_2)$ equal to one near
$\overline B_{1/2}$; then
$\operatorname{supp}\nabla_{\!H}\psi\Subset K$. For small $\la>0$,
the function $\psi_\la=\psi\circ\delta_{1/\la}$ is supported in
$\Omega$ and satisfies $\psi_\la(e)=1$. In \eqref{massloc} we
substitute $y=\delta_\la x$. The horizontal gradient of $u$
contributes the factor $\la^{D-1}$, that of $\psi_\la$ the factor
$\la^{-1}$, and Haar measure the factor $\la^Q$. Since
\[
 Q+(D-1)(p-1)-1=0,
\]
the factors cancel and give
\[
 \kappa=\int_K\sa\mathcal A(\nabla_{\!H}u_\la),
                    \nabla_{\!H}\psi\da\dd x .
\]
The mass identity for $\Gamma_p$ gives, with the same test
function,
\[
 a=\int_K\sa\mathcal A(\nabla_{\!H}\Gamma_p),
                 \nabla_{\!H}\psi\da\dd x .
\]
Put $w=\gamma\Gamma_p$. By \eqref{homogeneous},
$\la^{-D}v(\delta_\la x)=v(x)$; hence \eqref{localbound} gives
\[
 |u_\la(x)-w(x)|
 =\la^{-D}|u(\delta_\la x)-\gamma v(\delta_\la x)|
 \le M\la^{-D}
 \qquad\bigl(x\in B_4\setminus\overline B_{1/4}\bigr)
\]
when $\la<R/4$. Since $D<0$, the right-hand side tends to zero.
Thus $u_\la\to w$ uniformly on this annulus, and the $u_\la$
are bounded there independently of $\la$.
Caccioppoli's inequality, with a cutoff supported in
$B_4\setminus\overline B_{1/4}$, gives
\[
 \int_{B_3\setminus\overline B_{1/3}}
       |\nabla_{\!H}u_\la|^p\dd x\le C .
\]
Choose a nonnegative smooth cutoff $\zeta$ supported in
$B_3\setminus\overline B_{1/3}$ and equal to one on $K$.
Both $u_\la$ and $w$ are $p$-harmonic on a neighborhood of its
support. The function $\zeta(u_\la-w)$ belongs to $W^{1,p}_{H,0}$
there. The fluxes belong to $L^{p/(p-1)}$, so we may use it in
their weak equations and subtract:
\[
 \begin{aligned}
 &\int\zeta\,H(\nabla_{\!H}u_\la,\nabla_{\!H}w)\dd x\\
 &\qquad=-\int(u_\la-w)
       \bigl(\mathcal A(\nabla_{\!H}u_\la)
             -\mathcal A(\nabla_{\!H}w)\bigr)
             \cdot\nabla_{\!H}\zeta\dd x .
 \end{aligned}
\]
The $L^p$ bound for $\nabla_{\!H}u_\la$ makes the fluxes on the
right uniformly bounded in $L^{p/(p-1)}$. The remaining factor
$u_\la-w$ tends to zero uniformly. Since $H\ge0$ and
$\zeta=1$ on $K$, we obtain
\[
 \int_K H(\nabla_{\!H}u_\la,\nabla_{\!H}w)\dd x
 \longrightarrow0\qquad(\la\downarrow0).
\]

To conclude that the gradients converge, fix $\varepsilon>0$
and $N>\varepsilon$. On the set where
$|\nabla_{\!H}u_\la|+|\nabla_{\!H}w|\le N$ but
$|\nabla_{\!H}u_\la-\nabla_{\!H}w|\ge\varepsilon$,
homogeneity of $H$ and \eqref{modulus} give
\[
 H(\nabla_{\!H}u_\la,\nabla_{\!H}w)
 \ge\varepsilon^p m_{\varepsilon/N}.
\]
Here $m_{\varepsilon/N}>0$ is independent of $x$, since the field
is autonomous. The $L^p$ gradient bounds show that the set where
$|\nabla_{\!H}u_\la|+|\nabla_{\!H}w|>N$ has measure at most
$CN^{-p}$. Letting first $\la\downarrow0$ and then
$N\to\infty$ proves that
$\nabla_{\!H}u_\la\to\nabla_{\!H}w$ in measure on $K$.
By continuity of $\mathcal A$,
\[
 \mathcal A(\nabla_{\!H}u_\la)
 \longrightarrow\mathcal A(\nabla_{\!H}w)
 \qquad\text{in measure on }K.
\]
For every measurable $E\subset K$, H\"older's inequality and the
gradient bounds give
\[
 \int_E|\mathcal A(\nabla_{\!H}u_\la)|\dd x
 \le C|E|^{1/p},
\]
with the same estimate for $w$. The fluxes are uniformly
integrable, and their convergence in measure is therefore
convergence in $L^1(K)$. As $\nabla_{\!H}\psi$ is bounded and
supported in $K$, we may pass to the limit in the identity for
$\kappa$. Using $w=\gamma\Gamma_p$ and \eqref{degreeA}, we find
\[
 \begin{aligned}
 \kappa
 &=\int_K\sa\mathcal A(\nabla_{\!H}w),
                 \nabla_{\!H}\psi\da\dd x\\
 &=\gamma^{p-1}
   \int_K\sa\mathcal A(\nabla_{\!H}\Gamma_p),
                 \nabla_{\!H}\psi\da\dd x
 =a\gamma^{p-1}.
 \end{aligned}
\]
Substituting this value in \eqref{massloc} completes the proof.

\end{proof}

The pole mass determines the constant:
$\gamma=(\kappa/a)^{1/(p-1)}$. In particular, $\gamma$ does not
depend on the subsequence used in \eqref{spheresloc}.

\section*{Declaration on the use of AI}

In preparing this manuscript, the author used ChatGPT to discuss
details of the proofs and to assist with the exposition and
bibliographic checks. The mathematical problems, ideas, results, and arguments
are those of the author, who assumes full responsibility for the manuscript.

\end{document}